\documentclass[11pt]{amsart}
\usepackage[margin=2.7cm]{geometry}
\usepackage{amsmath,amssymb,amsthm,mathtools}
\usepackage{enumitem}
\usepackage[most]{tcolorbox}
\usepackage{mathrsfs}
\usepackage[expansion=false]{microtype}
\usepackage[colorlinks=true,linkcolor=blue!50!black,citecolor=green!40!black,urlcolor=blue!50!black]{hyperref}

\newtheorem{theorem}{Theorem}[section]
\newtheorem{proposition}[theorem]{Proposition}
\newtheorem{conjecture}[theorem]{Conjecture}
\newtheorem{lemma}[theorem]{Lemma}
\newtheorem{corollary}[theorem]{Corollary}

\theoremstyle{definition}
\newtheorem{definition}[theorem]{Definition}

\newtheorem{remark}[theorem]{Remark}

\newtcolorbox{idea}{colback=gray!6,colframe=gray!45,boxrule=0.4pt,arc=2pt,left=6pt,right=6pt,top=4pt,bottom=4pt,
  fonttitle=\bfseries\small,coltitle=black,title={Idea of this section}}

\newcommand{\C}{\mathbb{C}}
\newcommand{\Z}{\mathbb{Z}}
\newcommand{\Q}{\mathbb{Q}}
\newcommand{\F}{\mathbb{F}}
\newcommand{\cO}{\mathcal{O}}
\newcommand{\fp}{\mathfrak{p}}
\newcommand{\kk}{\Bbbk}

\newcommand{\N}{\mathsf{N}}

\makeatletter
\newcommand{\@addressinfo}{}\newcommand{\@emailinfo}{}
\makeatother
\title[Lower bounds for the dimensions of KBSM]{Lower bounds for the dimension of Kauffman bracket skein modules\\ by reduction modulo primes}
\author{Renaud Detcherry}
\address{Institut de Math\'ematiques de Bourgogne, UMR 5584 CNRS, Universit\'e Bourgogne Franche-Comt\'e, F-21000 Dijon, France}
\email{renaud.detcherry@u-bourgogne.fr}
\date{}
\begin{document}

\begin{abstract}
Let $M$ be a closed oriented 3-manifold. We show that $\dim_{\Q(A)}\mathcal S(M;\Q(A))$ is at least the sum of the
multiplicities of the isolated non-central points of the $SL_2(\C)$-character scheme of $M$, plus the number of central
characters when $M$ is a rational homology sphere. In particular, if the character scheme is finite then
$\dim_{\Q(A)}\mathcal S(M;\Q(A))\ge\dim_\C\C[\chi(M)]$, with no tameness hypothesis. The input at roots of unity is
the computation of localized skein modules at non-central characters, achieved in \cite{FTFKB,Kit}. The new ingredient is an integral form of
these localized modules over a ring of cyclotomic integers localized at a prime $\fp$ above $p$: modulo $\fp$ they become
the local rings of the character scheme at a Frobenius twist of the character. This gives a control which is uniform in
$p$ and allows one to pass from roots of unity of order $2p$ to generic $A$. As an application of the same methods, we show that
for a knot $K$, every element of the saturated peripheral ideal of $K$ vanishes at $A=-1$ on the components of the
$SL_2(\C)$-character variety of $\partial E_K$ coming from components for the knot exterior on which the restriction map is proper.
\end{abstract}
\maketitle

\section{Introduction and statements}

\subsection{Background}

The Kauffman bracket skein module $\mathcal S(M;R)$ of an oriented 3-manifold $M$ was introduced independently by Przytycki
\cite{Prz91} and Turaev \cite{Tur88}. It is the $R$-module spanned by isotopy classes of framed links in $M$ (including the empty
link $\varnothing$), modulo the Kauffman bracket relations
\[
L_\times=A\,L_0+A^{-1}L_\infty,\qquad L\sqcup\bigcirc=(-A^2-A^{-2})\,L ,
\]
where $L_\times,L_0,L_\infty$ differ only in a ball, as in the Kauffman bracket. Kauffman's state sum shows that
$\mathcal S(S^3;\Z[A^{\pm1}])$ is free on $\varnothing$, the coefficient of a link being its Kauffman bracket. In general, skein
modules quantize character varieties: at $A=-1$ one recovers the coordinate ring of the $SL_2(\C)$-character scheme
\cite{Bul97,PS00}. They are notoriously hard to compute. Over $\Q(A)$ they are known for lens spaces and $S^2\times S^1$
\cite{HP93,HP95}, the 3-torus \cite{Car17,Gil18}, products $\Sigma\times S^1$, closed irreducible non-Haken Seifert manifolds
\cite{DKS24}, and the Dehn fillings of the figure-eight knot \cite{DKS}, among a few other
families. For the non-Haken Seifert manifolds and for almost all fillings of the figure-eight knot the dimension equals the number
of characters $|X(M)|$.

The following finiteness theorem was conjectured by Witten.

\begin{theorem}[{Gunningham--Jordan--Safronov \cite[Theorem 1]{GJS23}; see also \cite{BD25,JR25}}]\label{thm:GJS}
For every closed oriented 3-manifold $M$, $\mathcal S(M;\Q(A))$ is a finite dimensional $\Q(A)$-vector space.
\end{theorem}

The proof of \cite{GJS23} does not compute the dimension; \cite{BD25} gives an effective upper bound. Conjecturally the
dimension has the following interpretation, where $HP^0_\#(M)$ is the degree zero part of the Abouzaid--Manolescu
$SL_2(\C)$-Floer homology of $M$ \cite{AM20}.

\begin{conjecture}[{Gunningham--Jordan--Safronov \cite[\S6.3]{GJS23}}]\label{conj:AM}
For every closed oriented 3-manifold $M$, $\dim_{\Q(A)}\mathcal S(M;\Q(A))=\dim_\C HP^0_\#(M)$.
\end{conjecture}

When $M$ is an integral homology sphere with $\chi(M)$ finite and reduced, the right hand side is the number of characters
\cite[Proposition 10.1]{DKS}. Lower bounds are already delicate: it is not known whether $\mathcal S(M;\Q(A))\neq0$ for
every closed $M$ \cite[Conjecture 1.6]{DKS}, which is proved for rational homology spheres \cite[Theorem 1.7]{DKS}. The following
conjecture asks that, apart from the two obvious exceptions, skein modules of prime closed 3-manifolds are not one dimensional.

\begin{conjecture}[{Kirby's list \cite[Problem 3.65]{Kir97}; see also \cite[Question 10.5]{DKS}}]\label{conj:kirby}
If $M$ is a prime closed oriented 3-manifold other than $S^3$ and $S^2\times S^1$, then
$\dim_{\Q(A)}\mathcal S(M;\Q(A))\ge2$.
\end{conjecture}

Corollary~\ref{cor:hyp} below proves Conjecture~\ref{conj:kirby} for closed hyperbolic 3-manifolds.

Throughout, $M$ is a closed connected oriented 3-manifold and $\mathcal S(M;R)$ its Kauffman bracket skein module over a
commutative ring $R$ with a distinguished invertible element $A$. Let $\chi(M)=\operatorname{Hom}(\pi_1M,SL_2)/\!\!/SL_2$ be the
character scheme, $\C[\chi(M)]$ its coordinate ring and $X(M)$ its set of closed points. A character is \emph{central} if it is
the character of a representation with values in $\{\pm I\}$. For an isolated point $x$ of $\chi(M)$ let
$m_x=\dim_\C\cO_{\chi(M),x}$ be its multiplicity; $x$ is \emph{reduced} if $m_x=1$.

Following \cite[\S1]{DKS}, a $\Q[A^{\pm1}]$-module $S$ is \emph{tame} if it is a direct sum of cyclic $\Q[A^{\pm1}]$-modules and,
for at least one odd $N$, it does not contain $\Q[A^{\pm1}]/(\phi_{2N})$ as a submodule, where $\phi_{2N}$ is the $2N$-th
cyclotomic polynomial. Every finitely generated $\Q[A^{\pm1}]$-module is tame.

Other than explicit computations, the main tool to compute dimensions of Kauffman bracket skein modules is the following
theorem:

\begin{theorem}[{Detcherry--Kalfagianni--Sikora \cite[Theorem 1.1]{DKS}}]\label{thm:DKS}
If $M$ is a closed 3-manifold with tame $\mathcal S(M;\Q[A^{\pm1}])$, then
\[
|X(M)|\ \le\ \dim_{\Q(A)}\mathcal S(M;\Q(A))\ \le\ \dim_\C\C[\chi(M)].
\]
In particular, if $\chi(M)$ is reduced, then $\dim_{\Q(A)}\mathcal S(M;\Q(A))=|X(M)|$.
\end{theorem}

Tameness forces $X(M)$ to be finite \cite[\S1]{DKS}. Kitaeff \cite[Remark 1.6, \S3.5]{Kit} showed that the left
inequality improves to $\dim_\C\C[\chi(M)]$, so that equality holds in the tame case without the reducedness assumption.
Detcherry--Kalfagianni--Sikora conjectured \cite[Conjecture 10.4]{DKS} that for every closed $M$,
$\dim_{\Q(A)}\mathcal S(M;\Q(A))$ is at least the number of reduced isolated points of $\chi(M)$.

\subsection{Results}
The approach of this note is through roots of unity. At a root of unity $\zeta$ of order $2N$ ($N$ odd), the skein module
$\mathcal S_\zeta(M)$ is a module over the coordinate ring of the character scheme, and it splits off a summand at each isolated
character $x$, whose dimension Kitaeff computed at non-central $x$. Dimension can only jump up under specialization, so this does
not directly bound the dimension at generic $A$. We get around this by finding links, independent of the root of unity, whose
images in these summands are linearly independent for all roots of unity of order $2p$, $p$ a large prime; this is done by reducing
integral forms of the summands modulo a prime above $p$.

\begin{theorem}\label{thm:main}
Let $M$ be a closed oriented 3-manifold. Then
\[
\dim_{\Q(A)}\mathcal S(M;\Q(A))\ \ge\ \sum_{x\ \text{isolated, non-central}} m_x\ +\ c(M),
\]
where $c(M)=|H^1(M;\Z/2)|$ if $b_1(M)=0$ and $c(M)=0$ if $b_1(M)>0$.
\end{theorem}

When $b_1(M)=0$ the central characters are reduced isolated points (Proposition~\ref{prop:H1}), so $c(M)$ is the sum of their
multiplicities; when $b_1(M)>0$ central characters are not isolated. Hence Theorem~\ref{thm:main} implies
\cite[Conjecture 10.4]{DKS}, and:

\begin{corollary}\label{cor:finite}
If $\chi(M)$ is finite, then $\dim_{\Q(A)}\mathcal S(M;\Q(A))\ge\dim_\C\C[\chi(M)]$.
\end{corollary}

The method also shows that the empty link survives at generic $A$ as soon as there is one isolated character:

\begin{corollary}\label{cor:empty}
If $\chi(M)$ has at least one isolated point, then $\varnothing$ is not a torsion element of $\mathcal S(M;\Z[A^{\pm1}])$; in
particular $[\varnothing]\neq0$ in $\mathcal S(M;\Q(A))$.
\end{corollary}
This proves the non-vanishing conjecture \cite[Conjecture 1.6]{DKS} for such $M$, in the strong form that the empty link
itself is non-zero.

The treatment of central characters also gives the following complement to Kitaeff's work on Dehn fillings. For a knot $K$
in $S^3$ with exterior $E_K$, consider the condition
\[
(\star)\qquad \mathcal S(E_K;\Q[A^{\pm1}])\ \text{is finitely generated over}\ \mathcal S(\partial E_K;\Q[A^{\pm1}]),
\]
which holds for two-bridge knots \cite[Theorem 2]{Le06}. Kitaeff proved \cite[Theorem 1.7, Corollary 1.8]{Kit} that under
$(\star)$, for all but finitely many slopes $r$, $X(E_K(r))$ is finite and
$\dim_{\Q(A)}\mathcal S(E_K(r))=\dim_\C\mathcal S_\zeta(E_K(r))$ for all but finitely many primitive $2N$-th roots of unity $\zeta$ with
$N$ odd.

\begin{corollary}\label{cor:kit}
Let $K$ satisfy $(\star)$. For all but finitely many slopes $r$,
\[
\dim_{\Q(A)}\mathcal S(E_K(r);\Q(A))=\dim_\C\C[\chi(E_K(r))],
\]
the number of characters of $E_K(r)$ counted with multiplicity.
\end{corollary}

Here is how Corollary~\ref{cor:kit} follows. When $\chi(M)$ is finite, $\mathcal S_\zeta(M)$ is the direct sum of the localized
skein modules at the points of $\chi(M)$. Kitaeff computed the summands at non-central points \cite[Theorem 3.8]{Kit}, showed that
the summands at the central points are all isomorphic \cite[Proposition 3.9]{Kit}, and conjectured that they are one-dimensional
\cite[Conjecture 3.12]{Kit}; this is the only missing input to promote his inequalities into the equality
$\dim_\C\mathcal S_\zeta(M)=\dim_\C\C[\chi(M)]$. We prove that the localized skein modules at central characters of a rational
homology sphere are one-dimensional for $\zeta$ of order $2p$ with $p$ a large prime (Proposition~\ref{prop:central}), and
\cite[Theorem 1.7]{Kit} allows us to take such a $\zeta$.

Finally, we use Theorem~\ref{thm:main} to give a partial answer to Conjecture~\ref{conj:kirby}.

\begin{corollary}[Closed hyperbolic manifolds]\label{cor:hyp}
Let $M$ be a closed hyperbolic 3-manifold with invariant trace field $k\Gamma$, $N=|H^1(M;\Z/2)|$, and $c(M)$ as defined in Theorem~\ref{thm:main}. Then
\[
\dim_{\Q(A)}\mathcal S(M;\Q(A))\ \ge\ [k\Gamma:\Q]\cdot N\ +\ c(M)\ \ge\ 2 .
\]
\end{corollary}

\begin{corollary}[Rational homology spheres]\label{cor:qhs}
If $M$ is a rational homology sphere, then
\[
\dim_{\Q(A)}\mathcal S(M;\Q(A))\ge|H_1(M;\Z/2)|.
\]
In particular, Conjecture~\ref{conj:kirby} holds for rational homology spheres $M$ with $H_1(M;\Z/2)\neq0$.
\end{corollary}
This improves the bound $\dim_{\Q(A)}\mathcal S(M;\Q(A))\ge1$ of \cite[Theorem 1.7]{DKS}.

\subsection{Peripheral ideals and the AJ conjecture}
As an application of the methods behind Theorem~\ref{thm:main}, we obtain information on peripheral ideals of knots, in the
direction of the AJ conjecture.

Let $M$ be a compact oriented 3-manifold with $\partial M=T^2$, for instance the exterior $E_K$ of a knot $K\subset S^3$. Gluing a
collar of the boundary makes $\mathcal S(M;\Z[A^{\pm1}])$ a module over the skein algebra $\mathcal S(T^2;\Z[A^{\pm1}])$. Following
Frohman, Gelca and LoFaro \cite{FGL02}, the \emph{peripheral ideal} of $M$ is the left ideal
\[
\mathcal I_M=\{z\in\mathcal S(T^2;\Z[A^{\pm1}])\ :\ z\cdot\varnothing=0\ \text{in}\ \mathcal S(M;\Z[A^{\pm1}])\}.
\]
Let $\varepsilon:\mathcal S(T^2;\Z[A^{\pm1}])\to\mathcal S_{-1}(T^2;\C)\cong\C[\chi(T^2)]$ be the specialization at $A=-1$ followed by
Theorem~\ref{thm:PS}, and $r:\chi(M)\to\chi(T^2)$ the restriction map. The image of $r$ is described by the A-polynomial of
Cooper, Culler, Gillet, Long and Shalen \cite{CCGLS94}, together with the curve of abelian characters. The AJ conjecture, formulated
by Garoufalidis \cite{Gar04} in terms of recursion relations for the colored Jones polynomials, predicts that quantum invariants
recover the A-polynomial at $A=-1$. Frohman, Gelca and LoFaro \cite{FGL02} proposed the peripheral ideal as a non-commutative
A-ideal, and L\^e \cite{Le06} studied the AJ conjecture through skein modules. In the language of skein modules, the
conjecture compares $r(\chi(M))$ with the zero set of $\varepsilon$ applied to the \emph{saturated} peripheral ideal
\[
\widetilde{\mathcal I}_M=\{z'\in\mathcal S(T^2;\Z[A^{\pm1}])\ :\ (A+1)^kz'\in\mathcal I_M\ \text{for some}\ k\ge0\}.
\]
The AJ conjecture predicts that, after specialization at $A=-1$, the recurrence relations for the colored Jones polynomials
recover exactly the A-polynomial, together with the factor $L-1$. It had been verified for torus knots \cite{Hik04}, for most
two-bridge knots \cite{Le06,LT15}, and for some pretzel knots \cite{LT15}. It has recently been disproved: Li, Li and Sun showed
that for Whitehead doubles of torus knots the specialization of the recurrence polynomial contains an irreducible factor coprime
to the A-polynomial \cite{LLS}, and Acu\~na showed that the strong AJ conjecture fails for the hyperbolic prime knot $8_{11}$,
whose specialized recurrence polynomial carries an extra trefoil factor \cite{Acu} (see the references there for earlier
counterexamples among composite knots). Since elements of $\widetilde{\mathcal I}_{E_K}$ give recurrence relations for the colored
Jones polynomials (see below), the zero set of $\varepsilon(\widetilde{\mathcal I}_{E_K})$ can likewise be strictly larger than
$\overline{r(\chi(E_K))}$. What remains is the following inclusion, which is the direction verified by Detcherry and Garoufalidis
for diagrammatic recurrences \cite{DG}.

\begin{conjecture}[{Skein AJ inclusion; compare \cite{FGL02,Le06,DG}}]\label{conj:AJ}
For a knot $K\subset S^3$, the zero set of $\varepsilon(\widetilde{\mathcal I}_{E_K})$ in $\chi(T^2)$ contains the Zariski closure of
$r(\chi(E_K))$.
\end{conjecture} If $\mathcal S(M;\Z[A^{\pm1}])$ has no $(A+1)$-torsion, for instance when it is free, as for two-bridge knots \cite{Le06}, then
$\widetilde{\mathcal I}_M=\mathcal I_M$ and $\varepsilon(\mathcal I_M)$ vanishes on $r(\chi(M))$, simply because
$\mathcal S_{-1}(M;\C)\cong\C[\chi(M)]$. Without this assumption, the vanishing is not clear, because $z'\cdot\varnothing$ may be
a non-zero $(A+1)$-torsion element.

Elements of the saturated peripheral ideal give recurrence relations for the colored Jones polynomials
\cite{FGL02,Le06}. Roughly, gluing a solid torus $V$ to $E_K$ so as to obtain $S^3$ gives a pairing
$\mathcal S(E_K)\otimes_{\mathcal S(T^2)}\mathcal S(V)\to\mathcal S(S^3)=\Z[A^{\pm1}]$, and pairing $\varnothing$ with the cores of $V$ colored by
the Chebyshev polynomials $S_{n-1}$ gives the colored Jones polynomials $J_K(n)$. On these colored cores, the meridian curve of
$\partial E_K$ acts by multiplication by $-A^{2n}-A^{-2n}$ and the longitude by a shift $n\mapsto n\pm1$, so that $\mathcal S(T^2)$
acts on functions of $n$ by $q$-difference operators (this is the Frohman--Gelca description of $\mathcal S(T^2)$ as the
symmetric part of a quantum torus). If $z\cdot\varnothing=0$ then the operator of $z$ annihilates $n\mapsto J_K(n)$, and if
$(A+1)^kz'\cdot\varnothing=0$ the same holds for $z'$, since $\Z[A^{\pm1}]$ has no zero divisors; see \cite{Le06} for details.
Detcherry and Garoufalidis
showed that every recurrence relation for the colored Jones polynomials arising from a diagrammatic state sum has a
classical limit vanishing on the A-polynomial curve \cite{DG}. Theorem~\ref{thm:AJ} below is an analogue of their result for the
$q$-difference relations coming from elements of the saturated peripheral ideal: their classical limits also vanish on the
A-polynomial curve (if the restriction map is proper).

The saturated ideal is the natural object here, for the following reason. Belletti and Detcherry showed that $\mathcal I_{E_K}\neq0$
for every knot $K$ \cite[Corollary 1.7]{BD25}. If $0\neq z\in\mathcal I_{E_K}$, write $z=(A+1)^kz'$ with $z'$ not divisible by $A+1$; then
$z'\in\widetilde{\mathcal I}_{E_K}$ and $\varepsilon(z')\neq0$, so $\varepsilon(\widetilde{\mathcal I}_{E_K})\neq0$. On the other hand, it is
not known whether $\varepsilon(\mathcal I_{E_K})\neq0$: it could happen that every element of $\mathcal I_{E_K}$ is divisible by $A+1$, in
which case the zero set of $\varepsilon(\mathcal I_{E_K})$ is all of $\chi(T^2)$. For $\mathcal I_{E_K}$ the inclusion of
$r(\chi(E_K))$ in the zero set is immediate, but the statement may be empty; for $\widetilde{\mathcal I}_{E_K}$ it is meaningful, but
it is no longer clear. Our method gives this inclusion on all components of $r(\chi(M))$ on which $r$ is proper:

\begin{theorem}\label{thm:AJ}
Let $M$ be a compact oriented 3-manifold with $\partial M=T^2$, and let $V$ be an irreducible component of the Zariski closure of
$r(\chi(M))$ such that $r:r^{-1}(V)\to V$ is proper. Then $\varepsilon(z')$ vanishes on $V$ for every $z'\in\widetilde{\mathcal I}_M$.
\end{theorem}
In particular, if $r$ is proper on $\chi(M)$, then the zero set of $\varepsilon(\widetilde{\mathcal I}_M)$ contains the closure of
$r(\chi(M))$, with no assumption on torsion in the skein module.

The properness hypothesis holds for all components when $K$ is small, i.e.\ when $E_K$ contains no closed essential surface, for
instance for two-bridge knots and torus knots. Indeed, by Culler and Shalen \cite{CS83}, if $r$ is not proper over some component, then
some curve in $\chi(E_K)$ has an ideal point at which the traces of all peripheral elements remain bounded, and such an ideal point
gives rise to a closed essential surface in $E_K$. Hence Theorem~\ref{thm:AJ} proves Conjecture~\ref{conj:AJ} for all small knots.
Combining Theorem~\ref{thm:AJ} with \cite{BD25}, for a small knot $K$ the zero set of
$\varepsilon(\widetilde{\mathcal I}_{E_K})$ is a curve containing the closure of $r(\chi(E_K))$. Equivalently, let
$q:(\C^*)^2\to\chi(T^2)$ be the quotient map, so that $\C[\chi(T^2)]=\C[m^{\pm1},l^{\pm1}]^\sigma$ with $\sigma(m,l)=(m^{-1},l^{-1})$, and
let $A_K^{\rm red}$ be the product of the distinct irreducible factors of the A-polynomial of $K$. Then, in the unique factorization
domain $\C[m^{\pm1},l^{\pm1}]$, the polynomial $(l-1)A_K^{\rm red}(m,l)$ divides $q^*\varepsilon(z')$ for every
$z'\in\widetilde{\mathcal I}_{E_K}$, and some such $q^*\varepsilon(z')$ is non-zero. (Divisibility is taken in the Laurent ring rather than
in the invariant ring, which is not factorial, and in which $(l-1)A_K^{\rm red}$ is only invariant up to a unit.) The proof
(Section~\ref{sec:AJ}) uses Dehn fillings $M(a/b)$ whose isolated characters are dense in $V$, and applies the reduction modulo
primes of Section~\ref{sec:loc} to these fillings.
\medskip

\paragraph{\textbf{Organization of the paper.}} Section~\ref{sec:prereq} collects the algebraic tools: base change, Nakayama's lemma, reduction modulo
a prime above $p$, Frobenius twists, isolated points and their spreading out. Section~\ref{sec:skein} quotes the
skein-theoretic results used. Section~\ref{sec:loc} constructs integral forms of the localized skein modules and computes their
reductions. Section~\ref{sec:proof} contains the proofs of Theorem~\ref{thm:main} and of Corollaries~\ref{cor:finite}, \ref{cor:empty},
\ref{cor:kit} and~\ref{cor:qhs}, Section~\ref{sec:hyp} proves Corollary~\ref{cor:hyp}, and Section~\ref{sec:AJ} proves
Theorem~\ref{thm:AJ}.
\medskip

\paragraph{\textbf{AI statement.}} Claude Opus 5.5 was used to obtain the mathematical content, and to write the paper.
\smallskip

\paragraph{\textbf{Acknowledgments.}} The author thanks G. Belletti, E. Kalfagianni, A. Sikora for their interest and helpful comments. The IMB, host institution of the author, receives support from the EIPHI Graduate School (contract ANR-17-EURE-0002).

\section{Algebraic prerequisites}\label{sec:prereq}

This section gathers the commutative algebra used later. Besides base change and Nakayama's lemma, the main points are a
congruence for Chebyshev polynomials, the behavior of local rings under Frobenius twists, and the fact that an isolated point of a
scheme of finite type over a ring of integers keeps its multiplicity modulo almost all primes.

\subsection{Base change, fibers and Nakayama's lemma}\label{ssec:bc}
All rings are commutative with unit. If $R\to R'$ is a ring homomorphism and $V$ an $R$-module, the \emph{base change} of $V$ to
$R'$ is the $R'$-module $V\otimes_RR'$. Base change is right exact, and commutes with quotients: if $V$ is presented as a
quotient of a free module by a submodule spanned by relations, then $V\otimes_RR'$ is the quotient of the corresponding free
$R'$-module by the images of the same relations. In particular skein modules commute with base change:
$\mathcal S(M;R)\otimes_RR'=\mathcal S(M;R')$, where $A\in R'$ is the image of $A\in R$.

Let $\cO$ be a discrete valuation ring with maximal ideal $\fp$, residue field $\kk=\cO/\fp$ and field of fractions $L$. For an
$\cO$-module $V$, the \emph{generic fiber} is $V\otimes_\cO L$ and the \emph{special fiber} is $V\otimes_\cO\kk=V/\fp V$; we write
$\bar v$ for the image of $v\in V$ in $V/\fp V$.

\begin{lemma}[{Nakayama's lemma, \cite[Corollary 2.7]{AM}}]\label{lem:nak}
Let $R$ be a local ring with maximal ideal $\mathfrak m$, $V$ a finitely generated $R$-module and $v_1,\dots,v_n\in V$ whose
images in $V/\mathfrak mV$ span it over $R/\mathfrak m$. Then $v_1,\dots,v_n$ generate $V$.
\end{lemma}

\begin{lemma}\label{lem:dvr}
Let $V$ be a finitely generated module over a discrete valuation ring $\cO$. Then $\dim_LV\otimes L\le\dim_\kk V/\fp V$, with
equality if and only if $V$ is free. In that case, $n=\dim_\kk V/\fp V$ elements of $V$ whose images span $V/\fp V$ form an
$\cO$-basis of $V$.
\end{lemma}
\begin{proof}
By the structure theorem for finitely generated modules over a principal ideal domain \cite[III, Theorem 7.3]{Lang},
$V\cong\cO^a\oplus\bigoplus_{i=1}^b\cO/\fp^{c_i}$ with $c_i\ge1$; the generic fiber has dimension $a$ and the special fiber
$a+b$. If $V$ is free of rank $n$, $n$ elements whose images span $V/\fp V$ generate $V$ by Lemma~\ref{lem:nak}, hence form a
basis.
\end{proof}

\subsection{Reduction modulo a prime above $p$}\label{ssec:cyclo}
Throughout, $p$ is an odd prime. Let $L$ be a number field containing a primitive $2p$-th root of unity $\xi$, $\fp\subset\cO_L$ a
prime above $p$, $\cO=(\cO_L)_\fp$ the localization (a discrete valuation ring with field of fractions $L$) and $\kk=\cO/\fp$ its
residue field, a finite field of characteriztic $p$. Since $\xi^2$ is a primitive $p$-th root of unity, $\bar\xi^2=1$, and
$\xi^p=-1$ forces $\bar\xi=-1$.

\subsection{Chebyshev polynomials modulo $p$}
The Chebyshev polynomials $T_k\in\Z[X]$ are defined by $T_0=2$, $T_1=X$ and $T_k=XT_{k-1}-T_{k-2}$. By induction,
$T_k(x+x^{-1})=x^k+x^{-k}$ in $\Z[x^{\pm1}]$.

\begin{lemma}\label{lem:cheb}
For $p$ an odd prime,
\[
X^p=T_p(X)+\sum_{k=1}^{(p-1)/2}\binom pk\,T_{p-2k}(X)\quad\text{in }\Z[X].
\]
Since $p$ divides $\binom pk$ for $0<k<p$, it follows that $T_p(X)\equiv X^p$ modulo $p\Z[X]$.
\end{lemma}
\begin{proof}
By Newton's binomial formula, in $\Z[x^{\pm1}]$,
\[
(x+x^{-1})^p=\sum_{k=0}^p\binom pk x^{p-2k}=x^p+x^{-p}+\sum_{k=1}^{(p-1)/2}\binom pk\bigl(x^{p-2k}+x^{-(p-2k)}\bigr),
\]
grouping the terms $k$ and $p-k$. Hence both sides of the claimed identity have the same image under the ring homomorphism
$\Z[X]\to\Z[x^{\pm1}]$, $X\mapsto x+x^{-1}$. This homomorphism is injective, since the image of a polynomial of degree $d$
with leading coefficient $c$ has the term $cx^d$ of highest degree in $x$.
\end{proof}

\subsection{Frobenius twists}\label{ssec:frob}
Let $\varphi:\kk\to\kk$, $x\mapsto x^p$, be the Frobenius automorphism of the finite field $\kk$. Let $A_0$ be a commutative
$\F_p$-algebra, $A=A_0\otimes_{\F_p}\kk$ and $X=\operatorname{Spec}A$. A point $x\in X(\kk)$ is a ring homomorphism $e_x:A_0\to\kk$,
extended $\kk$-linearly to $\hat e_x:A\to\kk$ with kernel $\mathfrak m_x$. Its \emph{Frobenius twist} $x^{(1/p)}$ is defined by
$e_{x^{(1/p)}}=\varphi^{-1}\circ e_x$; its coordinates are the $p$-th roots of those of $x$. Two maps relate $x$ and $x^{(1/p)}$:
\begin{itemize}
\item the \emph{Frobenius endomorphism} $F:X\to X$, the $\kk$-morphism with $F^*(a\otimes c)=a^p\otimes c$; on points
$F(y)=y^{(p)}$, so $F$ is a bijection on $\kk$-points with $F(x^{(1/p)})=x$;
\item the ring automorphism $\theta=\mathrm{id}\otimes\varphi^{-1}$ of $A$ (not $\kk$-linear).
\end{itemize}

\begin{lemma}\label{lem:twist}
Assume $A_0$ is of finite type. Let $x\in X(\kk)$ be an isolated point, so that $A=A_x\times A'$ with $A_x$ local, and let
$e_x\in A$ be the corresponding idempotent. Then:
\begin{enumerate}[label=(\alph*)]
\item $x^{(1/p)}$ is isolated, and its idempotent is $\theta(e_x)$; in particular $\theta$ restricts to a $\varphi^{-1}$-semilinear
ring isomorphism $A_x\to A_{x^{(1/p)}}$ which fixes the image of every element of $A_0$;
\item $F^*(e_x)=\theta(e_x)$.
\end{enumerate}
\end{lemma}
\begin{proof}
(a) For $a\otimes c\in A$, $\hat e_{x^{(1/p)}}(\theta(a\otimes c))=\varphi^{-1}(c)\varphi^{-1}(e_x(a))=\varphi^{-1}(\hat e_x(a\otimes c))$,
so $\theta(\mathfrak m_x)=\mathfrak m_{x^{(1/p)}}$. A ring automorphism maps the decomposition $A=A_x\times A'$, with $A_x$ local with
maximal ideal $\mathfrak m_x$, to the decomposition at $\theta(\mathfrak m_x)$. It fixes $a\otimes1$ for $a\in A_0$.

\smallskip\noindent
(b) $F^*(e_x)$ is an idempotent of $A$, and for a $\kk$-point $y$, $\hat e_y(F^*(e_x))=\hat e_{F(y)}(e_x)$, which is $1$ if
$F(y)=x$, i.e.\ $y=x^{(1/p)}$, and $0$ otherwise. An idempotent of a $\kk$-algebra of finite type is determined by the connected
components of its spectrum on which it equals $1$, hence $F^*(e_x)=\theta(e_x)$.
\end{proof}

\subsection{Character schemes and $H^1(M;\operatorname{ad}\rho)$}
\begin{proposition}[{Sikora \cite{Sik12}, see also Lubotzky--Magid \cite[Ch.~2]{LM}}]\label{prop:H1}
Let $\rho:\pi_1M\to SL_2(\C)$ be semisimple with $H^1(\pi_1M;\operatorname{ad}\rho)=0$. Then $\rho$ is scheme smooth
\cite[Corollary 45]{Sik12} and the Zariski tangent space of $\chi(M)$ at $[\rho]$ is
$T_0\bigl(H^1(\pi_1M;\operatorname{ad}\rho)/\!\!/S_\rho\bigr)=0$ \cite[Theorem 53]{Sik12}, where $S_\rho$ is the centralizer of $\rho$.
Consequently $[\rho]$ is a reduced isolated point of $\chi(M)$. In particular, if $b_1(M)=0$, every central character is a reduced
isolated point.
\end{proposition}
The consequence is standard: a zero Zariski tangent space means
$\mathfrak m=\mathfrak m^2$ in the local ring at $[\rho]$, which is then the residue field $\C$ by Lemma~\ref{lem:nak}. For a central
$\rho$, $\operatorname{ad}\rho$ is trivial and $H^1(M;\C^3)=0$ when $b_1(M)=0$.

\subsection{Spreading out isolated points}
\begin{lemma}\label{lem:spread}
Let $B$ be a finitely generated $\Z$-algebra, $K$ a number field and $x:B\to K$ a ring homomorphism which is an isolated point of
$\operatorname{Spec}(B\otimes K)$, of multiplicity $m$. There is a finite set $S$ of primes such that, with $\Lambda=\cO_{K,S}$:
\begin{enumerate}[label=(\alph*)]
\item $x(B)\subset\Lambda$, and $B_\Lambda=B\otimes\Lambda$ decomposes as $B_\Lambda=e B_\Lambda\times(1-e)B_\Lambda$, where
$e$ is an idempotent, $eB_\Lambda$ is a free $\Lambda$-module of rank $m$, and $eB_\Lambda\otimes K$ is the local ring of $x$;
\item for every prime $\fp$ of a number field $L\supset K$ above $p\notin S$, with residue field $\kk$, $\bar e$ is the idempotent of
the isolated point $\bar x$ of $\operatorname{Spec}(B\otimes\kk)$, and $\bar eB_\kk$ is its local ring, of dimension $m$.
\end{enumerate}
\end{lemma}
\begin{proof}
Over $K$, $B_K=(B_K)_x\times B'$ with idempotent $e$; inverting finitely many primes, $e\in B_\Lambda$ and $x(B)\subset\Lambda$. The
$\Lambda$-algebra $eB_\Lambda$ is of finite type and $eB_\Lambda\otimes_\Lambda K=(B_K)_x$ is finite dimensional over $K$, so after inverting finitely many more primes it is finite
and free of rank $m$, by generic freeness \cite[Theorem 14.4]{Eis}. The reduced ring $C=(eB_\Lambda)_{\rm red}$ is finite and torsion
free with $C\otimes K=K$, so $C\subset K$ is finite over $\Lambda$ and contains the image of $\Lambda$; hence $C=\Lambda$. Consequently, for $\kk$ the residue field of a prime of $\Lambda$ (or of $L\supset K$ above it), the base change
$\bar eB_\kk=eB_\Lambda\otimes_\Lambda\kk$ is local with residue field $\kk$. It is the local ring of $\bar x$ since
$B_\kk=\bar eB_\kk\times(1-\bar e)B_\kk$.
\end{proof}

\section{Skein modules prerequisites}\label{sec:skein}

We now quote what we need from skein theory: the relation with the character scheme at $A=-1$, the action of the character
scheme at roots of unity, the dimension of the localized modules at non-central characters, the Reshetikhin--Turaev functionals at
central characters, and a finite generation statement for skein algebras of surfaces.

We follow \cite{FKBL25,Kit,DKS}: $\mathcal S_\zeta(M;R)$ is spanned by framed unoriented links (including $\varnothing$) modulo the
Kauffman relations with variable $\zeta$. For $\zeta=-1$, $\mathcal S_{-1}(M;R)$ is a commutative algebra under disjoint union, in
which a framed power $\alpha^{(k)}$ of a knot equals $\alpha^k$.

\begin{theorem}[{Bullock \cite{Bul97}, Przytycki--Sikora \cite{PS00}; see \cite[Theorem 1.4]{Kit}}]\label{thm:PS}
There is an isomorphism $\mathcal S_{-1}(M;\C)\cong\C[\chi(M)]$ sending a link with components $K_1,\dots,K_l$ to the function
$\rho\mapsto\prod_i(-\operatorname{tr}\rho(K_i))$.
\end{theorem}
Both sides being defined over $\Q$, the same holds over any number field. Moreover $\mathcal S_{-1}(M;\Z)$ is a finitely generated
$\Z$-algebra: every link isotopes into a collar of a Heegaard surface $\Sigma$, so it is a quotient of $\mathcal S_{-1}(\Sigma;\Z)$,
which is generated as an algebra by finitely many curves (Theorem~\ref{thm:AF} below).

\begin{theorem}[{Bonahon--Wong \cite{BW16}, L\^e \cite{Le15}; see \cite[Theorem 1.9]{Kit}, \cite[\S2.3]{DKS}}]\label{thm:CF}
Let $\zeta$ be a primitive $2N$-th root of unity, $N$ odd. For framed links $L_0,L_1$ in $M$, the element $T_N(L_0)\cup L_1$ of
$\mathcal S_\zeta(M)$ depends only on $L_1$ and the homotopy class of $L_0$, and $L_0\mapsto T_N(L_0)$ satisfies the Kauffman
relations at $A=-1$. Consequently $L_0\cdot L_1=T_N(L_0)\cup L_1$ defines a structure of $\mathcal S_{-1}(M)$-module on
$\mathcal S_\zeta(M)$.
\end{theorem}
We write $\Phi_\zeta(a)\cup u$ for this action. The proof only uses skein relations with coefficients in $\Z[\zeta^{\pm1}]$, so the same
holds over any ring containing $\zeta$; in particular over $\cO$, compatibly with base change.

\begin{definition}[{\cite[\S1.4]{Kit}, \cite{FTFKB}}]
For $x\in X(M)$ with maximal ideal $\mathfrak m_x\subset\mathcal S_{-1}(M)$, the \emph{localized skein module} is
${\mathcal S_\zeta(M)}_x=\mathcal S_\zeta(M)\otimes_{\mathcal S_{-1}(M)}\mathcal S_{-1}(M)_{\mathfrak m_x}$. If $x$ is isolated with idempotent
$e_x$, then ${\mathcal S_\zeta(M)}_x=e_x\cdot\mathcal S_\zeta(M)$ is a direct summand of $\mathcal S_\zeta(M)$.
\end{definition}

\begin{theorem}[{Kitaeff \cite[Theorem 3.8]{Kit}}]\label{thm:Kit}
Let $\zeta$ be a primitive $2N$-th root of unity, $N$ odd, and $x$ an isolated non-central point of $\chi(M)$ of multiplicity $m_x$.
Then ${\mathcal S_\zeta(M)}_x\cong{\mathcal S_{-1}(M)}_x\cong\C^{m_x}$.
\end{theorem}
(This extends \cite{FTFKB}; the proof uses that non-central points lie in the Azumaya locus of the skein algebra of a Heegaard
surface \cite[Theorem 1.1.4]{GJS25}, \cite[Theorem 1.2]{KK}, and that the handlebody skein modules have generic dimension there
\cite[Theorem 12.1]{FKBL25}, \cite[Lemma 6.5]{KK}.)

\begin{theorem}[{Detcherry--Kalfagianni--Sikora \cite[Proposition 2.5]{DKS}}]\label{thm:RT}
Let $\zeta$ be a primitive $2N$-th root of unity, $N\ge3$ odd, and $c\in H^1(M;\Z/2)$. The map
$RT_c:\mathcal S_\zeta(M)\to\C$, $L\mapsto(-1)^{c(L)}RT^\zeta(M,L)$, built from the $SO(3)$ Reshetikhin--Turaev invariants, is a
surjective $\C[\chi(M)]$-equivariant map, where $\C[\chi(M)]$ acts on $\C$ through the central character corresponding to $c$.
\end{theorem}
Since the action of $\C[\chi(M)]$ on $\C$ factors through $\cO_{\chi(M),x}$, if the central character $x$ is isolated then $RT_c$
factors through ${\mathcal S_\zeta(M)}_x$, which is therefore non-zero.

\begin{theorem}[{Abdiel--Frohman \cite{AF17}; see \cite[Theorem 3.9]{FKBL19}}]\label{thm:AF}
Let $F$ be a finite type surface. There are simple closed curves $J_1,\dots,J_s$ on $F$ such that the products
$J_1^{k_1}\cdots J_s^{k_s}$, $\mathbf k\in\N^s$, span $\mathcal S(F;\Z[A^{\pm1}])$ as a $\Z[A^{\pm1}]$-module.
\end{theorem}
By base change these products span $\mathcal S_\zeta(F;R)$ for every ring $R$ and $\zeta\in R^\times$; in particular
$\mathcal S_{-1}(F;\Z)$ is generated as an algebra by $J_1,\dots,J_s$.

\begin{theorem}[{Frohman--Kania-Bartoszynska--L\^e \cite[Theorem 5.1]{FKBL19}}]\label{thm:FKBL51}
Let $F$ be a finite type surface, $\zeta$ a root of unity and $m=\operatorname{ord}(\zeta^4)$. Then $\mathcal S_\zeta(F;\C)$ is finitely
generated as a module over its center, by the skeins $T_{k_1}(J_1)\cdots T_{k_s}(J_s)$ with $0\le k_i<2m$.
\end{theorem}
We need the following integral version of this statement, over the Chebyshev--Frobenius image.

\begin{corollary}\label{cor:fg}
Let $F$ be a finite type surface, $J_1,\dots,J_s$ as in Theorem~\ref{thm:AF}, and $\xi\in\cO$ as in \S\ref{ssec:cyclo}. Then
$\mathcal S_\xi(F;\cO)$ is generated as a module over $\Phi_\xi(\mathcal S_{-1}(F;\cO))$ by the finitely many skeins
$J_1^{k_1}\cdots J_s^{k_s}$ with $0\le k_i<p$.
\end{corollary}
\begin{proof}
The proof is a straightforward adaptation of \cite[Theorem 5.1]{FKBL19}. The map $\Phi_\xi$ on $\mathcal S_{-1}(F;\cO)$ is the
Chebyshev homomorphism of \cite[Theorem 3.8]{FKBL19}, an algebra homomorphism into the center with $\Phi_\xi(\alpha)=T_p(\alpha)$ for a
simple loop $\alpha$; hence $T_p(J_j)^i=\Phi_\xi(J_j^i)$ is central and lies in the image of $\Phi_\xi$. Since $T_p$ is monic of degree
$p$, repeated Euclidean division shows that every $P\in\Z[X]$ can be written as
\[
P=T_p^d\,Q_d+T_p^{d-1}\,Q_{d-1}+\dots+T_p\,Q_1+Q_0,\qquad Q_i\in\Z[X],\ \deg Q_i<p .
\]
Applying this to $P=X^{k_j}$ for each $j$ and using that the $T_p(J_j)^i$ are central and in the image of $\Phi_\xi$, every product
$J_1^{k_1}\cdots J_s^{k_s}$ lies in the $\Phi_\xi(\mathcal S_{-1}(F;\cO))$-span of the $J_1^{k'_1}\cdots J_s^{k'_s}$ with $k'_i<p$. By
Theorem~\ref{thm:AF} these products span $\mathcal S_\xi(F;\cO)$.
\end{proof}

\section{Integral localized skein modules}\label{sec:loc}

The idea of this section is simple. At an isolated character we cut out a summand of the integral skein module, using the
idempotent of the character acting by threading. Modulo $\fp$, threading becomes the Frobenius endomorphism of a commutative
algebra, so the summand becomes a local ring of the character scheme, at a Frobenius-twisted point. Over $\C$ the summand is the
localized module computed by Kitaeff, and comparing the two dimensions shows that the integral summand is free.

Fix a Heegaard splitting $M=H_1\cup H_2$ of genus $\ge2$ and apply Lemma~\ref{lem:spread} to $B=\mathcal S_{-1}(M;\Z)$
(Theorem~\ref{thm:PS}) and finitely many isolated points $x_1,\dots,x_r$ of $\chi(M)$, defined over a number field $K$. Let $\Lambda$,
$e_j\in B_\Lambda$ and $S$ be as there (for all $j$ simultaneously). For $p\notin S$ let $\xi$, $L=K(\xi)$, $\fp$, $\cO\supset\Lambda$ and
$\kk$ be as in \S\ref{ssec:cyclo}. Define
\[
W_{j,\cO}:=e_j\cdot\mathcal S_\xi(M;\cO)=\Phi_\xi(e_j)\cup\mathcal S_\xi(M;\cO),
\]
a direct summand of $\mathcal S_\xi(M;\cO)$ for the action of Theorem~\ref{thm:CF}. By base change,
$W_{j,\cO}\otimes_\cO\C={\mathcal S_\xi(M)}_{x_j}$.

\begin{proposition}\label{prop:W}
\begin{enumerate}[label=(\alph*)]
\item $W_{j,\cO}$ is a finitely generated $\cO$-module.
\item $W_{j,\cO}\otimes\kk\cong{\mathcal S_{-1}(M;\kk)}_{\bar x_j^{(1/p)}}$, the local ring of the Frobenius twist of $\bar x_j$, of
dimension $m_{x_j}$; the class of a link $\ell$ goes to its image $\theta(e_j)\ell$ in that local ring.
\item If $\dim_\C{\mathcal S_\xi(M)}_{x_j}=m_{x_j}$, then $W_{j,\cO}$ is free of rank $m_{x_j}$.
\end{enumerate}
\end{proposition}
\begin{proof}
(a) Let $\Sigma=\partial H_1$ be the Heegaard surface. Every link in $M$ isotopes into a collar $\Sigma\times[-1,1]$ of $\Sigma$, so
the map $\mathcal S_\xi(\Sigma;\cO)\to\mathcal S_\xi(M;\cO)$ induced by the inclusion is surjective; it is compatible with the threading
actions, $\Phi_\xi(\mathcal S_{-1}(\Sigma;\cO))$ acting on $\mathcal S_\xi(M;\cO)$ through $\mathcal S_{-1}(\Sigma;\cO)\to B_\cO$. By
Corollary~\ref{cor:fg}, $\mathcal S_\xi(M;\cO)$ is spanned over $\Phi_\xi(B_\cO)$ by finitely many skeins $u_1,\dots,u_t$. Hence
$W_{j,\cO}$ is spanned over $\Phi_\xi(e_jB_\cO)$ by the $e_ju_i$; as $e_jB_\cO$ is a finite $\cO$-module, $W_{j,\cO}$ is finitely generated.

\smallskip\noindent
(b) By base change and $\bar\xi=-1$, $\mathcal S_\xi(M;\cO)\otimes\kk=\mathcal S_{-1}(M;\kk)=:A$, with $A=A_0\otimes\kk$,
$A_0=\mathcal S_{-1}(M;\F_p)$. In the commutative algebra $A$, $T_p^{\rm fr}(K)=T_p(K)=K^p$ (Lemma~\ref{lem:cheb}), so the reduction
of $\Phi_\xi$ is the Frobenius endomorphism $F^*$ of \S\ref{ssec:frob}, and the reduced action of $a\in A$ on $A$ is multiplication by
$F^*(a)$. Hence $W_{j,\cO}\otimes\kk=F^*(\bar e_j)A=\theta(\bar e_j)A$ by Lemma~\ref{lem:twist}(b), which is the local ring of
$\bar x_j^{(1/p)}$ by Lemma~\ref{lem:twist}(a); its dimension is $m_{x_j}$ by Lemma~\ref{lem:spread}(b) and Lemma~\ref{lem:twist}(a).

\smallskip\noindent
(c) This follows from (a), (b) and Lemma~\ref{lem:dvr}.
\end{proof}

\begin{corollary}\label{cor:basis}
Assume the hypothesis of Proposition~\ref{prop:W}(c) for all $j$. Let $\ell_1,\dots,\ell_n$ be framed links whose classes form a
$\Lambda$-basis of $\prod_je_jB_\Lambda$ (after enlarging $S$). Then the images of the $\ell_i$ form an $\cO$-basis of
$\bigoplus_jW_{j,\cO}$; in particular their classes in $\mathcal S_\xi(M;L)$ are linearly independent.
\end{corollary}
\begin{proof}
Their reductions form a basis of $\prod_j\bar e_jA$ (Lemma~\ref{lem:spread}(b)), hence, applying the semilinear bijection $\theta$
which fixes links (Lemma~\ref{lem:twist}(a)), a basis of $\prod_j\theta(\bar e_j)A=\bigoplus_jW_{j,\cO}\otimes\kk$
(Proposition~\ref{prop:W}(b)). By Nakayama, $n$ elements of the free module $\bigoplus_jW_{j,\cO}$ of rank $n$ reducing to a basis form a
basis. Linear independence in $\mathcal S_\xi(M;L)$ follows by projecting onto $\bigoplus_jW_{j,\cO}\otimes L$.
\end{proof}

\begin{proposition}\label{prop:central}
Assume $b_1(M)=0$, and let $x_j$ be a central character (a reduced isolated point by Proposition~\ref{prop:H1}). Then
$W_{j,\cO}=\cO\cdot\varnothing$ and $\dim_\C{\mathcal S_\xi(M)}_{x_j}=1$, for every odd prime $p\notin S$.
\end{proposition}
\begin{proof}
By Proposition~\ref{prop:W}(b) and Lemma~\ref{lem:spread}(b) with $m=1$, the special fiber of $W_{j,\cO}$ is $\kk$, spanned by the image
of $\varnothing$; by Proposition~\ref{prop:W}(a) and Lemma~\ref{lem:nak}, $W_{j,\cO}=\cO\cdot\varnothing$, so
$\dim_\C{\mathcal S_\xi(M)}_{x_j}\le1$. By Theorem~\ref{thm:RT} and the remark following it, ${\mathcal S_\xi(M)}_{x_j}\neq0$.
\end{proof}

The empty link is never lost in the localized modules at isolated points:

\begin{proposition}\label{prop:empty}
Let $x_j$ be an isolated point of $\chi(M)$, and $p\notin S$ an odd prime. Then $e_j\cdot\varnothing$ is part of an $\cO$-basis of
$W_{j,\cO}$. In particular $e_j\cdot\varnothing\neq0$ in ${\mathcal S_\xi(M)}_{x_j}$.
\end{proposition}
\begin{proof}
If $x_j$ is non-central, $W_{j,\cO}$ is free by Theorem~\ref{thm:Kit} and Proposition~\ref{prop:W}(c). If $x_j$ is central, then
$b_1(M)=0$ (otherwise central characters lie on the positive dimensional family of abelian characters), and $W_{j,\cO}=\cO\cdot\varnothing$
is free by Proposition~\ref{prop:central}. By Proposition~\ref{prop:W}(b), the image of $e_j\cdot\varnothing$ in $W_{j,\cO}\otimes\kk$ is the
unit $\theta(\bar e_j)$ of the local ring at $\bar x_j^{(1/p)}$, which is non-zero. Complete it to a basis of $W_{j,\cO}\otimes\kk$ by
images of elements of $W_{j,\cO}$; by Lemma~\ref{lem:dvr} these elements, together with $e_j\cdot\varnothing$, form an $\cO$-basis of
$W_{j,\cO}$. Since $W_{j,\cO}\otimes\C={\mathcal S_\xi(M)}_{x_j}$, the last claim follows.
\end{proof}

\begin{remark}
For a non-reduced isolated point, Proposition~\ref{prop:empty} does not imply that $\varnothing$ spans the reduced skein module
$W_{j}/\Phi_\xi(\mathfrak m_{x_j})W_j$: since $\Phi_\xi(\mathfrak m_{x_j})W_{j,\cO}\subset\fp W_{j,\cO}$, reduction modulo $\fp$ does not
see this quotient.
\end{remark}

\section{Proof of Theorem~\ref{thm:main}}\label{sec:proof}

Links giving a basis of the local rings at the characters to be counted remain independent at every root of unity of order
$2p$ with $p$ large; a linear relation over $\Q(A)$ would specialize to a non-trivial relation at such a root of unity.

\begin{proof}[Proof of Theorem~\ref{thm:main}]
Let $x_1,\dots,x_r$ be the isolated points counted in the statement: the isolated non-central points, and, if $b_1(M)=0$, the central
characters (reduced and isolated by Proposition~\ref{prop:H1}). Set $n=\sum_jm_{x_j}$, which is the right hand side of the theorem.

\emph{Step 1: test links.} By Theorem~\ref{thm:PS}, links span $\mathcal S_{-1}(M;K)\cong K[\chi(M)]$, which surjects onto
$\prod_j\cO_{\chi(M)_K,x_j}=\prod_je_jB_K$. Choose framed links $\ell_1,\dots,\ell_n$ whose classes form a $K$-basis of
$\prod_je_jB_K$, and enlarge $S$ so that they form a $\Lambda$-basis of $\prod_je_jB_\Lambda$.

\emph{Step 2: independence at roots of unity.} Let $p\notin S$ be odd, $\xi$ a primitive $2p$-th root of unity and $\fp\mid p$. For
non-central $x_j$, $\dim_\C{\mathcal S_\xi(M)}_{x_j}=m_{x_j}$ by Theorem~\ref{thm:Kit}. For central $x_j$ (when $b_1(M)=0$), $m_{x_j}=1$
and $\dim_\C{\mathcal S_\xi(M)}_{x_j}=1$ by Proposition~\ref{prop:central}. By
Corollary~\ref{cor:basis}, $[\ell_1],\dots,[\ell_n]$ are linearly independent in $\mathcal S_\xi(M;L)$.

\emph{Step 3: generic $A$.} Suppose $\sum_ic_i[\ell_i]=0$ in $\mathcal S(M;\Q(A))=\mathcal S(M;\Z[A^{\pm1}])\otimes\Q(A)$ with
$c_i\in\Z[A^{\pm1}]$ not all zero and $\gcd(c_i)=1$. There is $f\in\Z[A^{\pm1}]\setminus0$ with $f\sum_ic_i\ell_i=0$ in
$\mathcal S(M;\Z[A^{\pm1}])$. Specializing $A\mapsto\xi$ gives $f(\xi)\sum_ic_i(\xi)[\ell_i]=0$ in $\mathcal S_\xi(M;L)$. For $p$ large,
$f(\xi)\neq0$, and the $c_i(\xi)$ are not all zero (otherwise the cyclotomic polynomial $\Phi_{2p}$ would divide every $c_i$). This
contradicts Step 2. Hence $\dim_{\Q(A)}\mathcal S(M;\Q(A))\ge n$.
\end{proof}

\begin{proof}[Proof of Corollary~\ref{cor:finite}]
If $\chi(M)$ is finite then $b_1(M)=0$ (otherwise the abelian characters form a positive dimensional family), every point is isolated,
and the central characters are reduced; so $n=\dim_\C\C[\chi(M)]$.
\end{proof}

\begin{proof}[Proof of Corollary~\ref{cor:empty}]
Let $x$ be an isolated point of $\chi(M)$ and apply Section~\ref{sec:loc} to $x$. Suppose $f\cdot\varnothing=0$ in
$\mathcal S(M;\Z[A^{\pm1}])$ for some non-zero $f\in\Z[A^{\pm1}]$. For $p\notin S$ large enough, $f(\xi)\neq0$, and specializing $A\mapsto\xi$
and multiplying by the idempotent of $x$ gives $f(\xi)\,e_x\varnothing=0$ in ${\mathcal S_\xi(M)}_x$, contradicting
Proposition~\ref{prop:empty}. Hence $\varnothing$ is not torsion, and its image in
$\mathcal S(M;\Q(A))=\mathcal S(M;\Z[A^{\pm1}])\otimes\Q(A)$ is non-zero.
\end{proof}

\begin{proof}[Proof of Corollary~\ref{cor:kit}]
Let $r$ be a slope for which \cite[Theorem 1.7, Corollary 1.8]{Kit} apply, and $M=E_K(r)$. Then $\chi(M)$ is finite, hence
$b_1(M)=0$, and $\mathcal S_{-1}(M)\cong\C[\chi(M)]$ is Artinian, so $\mathcal S_\zeta(M)=\bigoplus_{x\in X(M)}{\mathcal S_\zeta(M)}_x$ for every
$\zeta$. Choose $\zeta=\xi$ a primitive $2p$-th root of unity with $p\notin S$ (Lemma~\ref{lem:spread} applied to all points of
$\chi(M)$) and outside the finitely many exceptions of \cite[Theorem 1.7]{Kit}. By Theorem~\ref{thm:Kit} the summand at a non-central
$x$ has dimension $m_x$, and by Proposition~\ref{prop:central} the summand at a central $x$ has dimension $1=m_x$. Hence
$\dim_{\Q(A)}\mathcal S(M)=\dim_\C\mathcal S_\xi(M)=\sum_xm_x=\dim_\C\C[\chi(M)]$.
\end{proof}

\begin{proof}[Proof of Corollary~\ref{cor:qhs}]
Since $b_1(M)=0$, Theorem~\ref{thm:main} gives $\dim_{\Q(A)}\mathcal S(M;\Q(A))\ge c(M)=|H^1(M;\Z/2)|$, and
\[
|H^1(M;\Z/2)|=|\operatorname{Hom}(H_1(M;\Z),\Z/2)|=|H_1(M;\Z/2)|.\qedhere
\]
\end{proof}

\section{Closed hyperbolic manifolds}\label{sec:hyp}

For a closed hyperbolic manifold, the holonomy, its lifts to $SL_2(\C)$ and their Galois conjugates are infinitesimally rigid,
so they give reduced isolated non-central characters, and it remains to count how many distinct characters arise.

\begin{proof}[Proof of Corollary~\ref{cor:hyp}]
Let $\rho:\pi_1M\to SL_2(\C)$ lift the holonomy (Culler \cite{Culler}) and $\Gamma=\rho(\pi_1M)$. By Weil's local rigidity
\cite{Weil}, $H^1(\pi_1M;\operatorname{ad}\rho)=0$, so $[\rho]$ is a reduced isolated irreducible point (Proposition~\ref{prop:H1}); the same holds
for every $\sigma\circ\rho\cdot\varepsilon$, $\sigma\in\operatorname{Gal}(\bar\Q/\Q)$, $\varepsilon\in H^1(M;\Z/2)$, since $\chi(M)$ is defined over
$\Q$ and $\operatorname{ad}(\rho\varepsilon)=\operatorname{ad}\rho$.

Let $\Gamma^{(2)}$ be the subgroup generated by squares and $k\Gamma=\Q(\operatorname{tr}\Gamma^{(2)})$ the invariant trace field
\cite[Ch.~3]{MR}. If two embeddings $\sigma,\tau$ of $\Q(\operatorname{tr}\Gamma)$ agree on $k\Gamma$, then $\sigma\rho$ and $\tau\rho$ have the same
character on $\Gamma^{(2)}$, which is Zariski dense, so after conjugation they agree on $\Gamma^{(2)}$; for $g\in\pi_1M$,
$\sigma\rho(g)\tau\rho(g)^{-1}$ commutes with $\tau\rho(\Gamma^{(2)})$, hence is $\pm I$, and $\sigma\chi_\rho=\varepsilon\cdot\tau\chi_\rho$ for some
$\varepsilon\in H^1(M;\Z/2)$. Conversely, characters attached to embeddings differing on $k\Gamma$ differ on squares, and the twists
$\chi_\rho\varepsilon$ are pairwise distinct (the trace cannot vanish on a coset of an index two subgroup, which is Zariski dense in
$SL_2$). Hence the characters $\tau\chi_{\rho\varepsilon}$ are $[k\Gamma:\Q]\cdot N$ distinct reduced isolated non-central points, and
Theorem~\ref{thm:main} gives the bound. Finally $k\Gamma$ is not real, since complex conjugation changes the sign of the volume of
the representation, so $[k\Gamma:\Q]\ge2$.
\end{proof}

\section{Peripheral ideals}\label{sec:AJ}

In this section we prove Theorem~\ref{thm:AJ}. The idea is to test the relation $z'\cdot\varnothing=0$, which holds at roots of
unity of order $2p$ because $(\xi+1)^k\neq0$, on the localized skein modules of Dehn fillings of $M$ at isolated characters. There the
integral localized module is free, so the relation survives reduction modulo $\fp$, where it becomes the vanishing of the classical
function $\varepsilon(z')$ at a Frobenius twist of the character. Such characters are dense in $V$.

Throughout, $M$ is a compact oriented 3-manifold with $\partial M=T^2$, and $r:\chi(M)\to\chi(T^2)$ is the restriction map. Fix a basis
$(\mu,\lambda)$ of $H_1(T^2;\Z)$. For a slope $s=a/b$, let $M(s)$ be the Dehn filling of $M$ along $a\mu+b\lambda$. Since
$\pi_1M\to\pi_1M(s)$ is surjective, $\chi(M(s))$ is a closed subscheme of $\chi(M)$. The quotient map
$q:(\C^*)^2\to\chi(T^2)$, sending $(m,l)$ to the character of $\mu\mapsto\operatorname{diag}(m,m^{-1})$,
$\lambda\mapsto\operatorname{diag}(l,l^{-1})$, is finite and surjective. Call a point of $\chi(T^2)$ \emph{central} if $m,l\in\{\pm1\}$,
and \emph{parabolic} if it is the character of a non-diagonalizable representation; there are finitely many such points.

\begin{lemma}\label{lem:dense}
Let $V$ be as in Theorem~\ref{thm:AJ}. Then $\dim V=1$, and the set of points $y\in V$ satisfying the following conditions is Zariski
dense in $V$: there is a slope $s$ such that every point of $r^{-1}(y)$ is a non-central character of $M(s)$ and an isolated point of
$\chi(M(s))$.
\end{lemma}
\begin{proof}
Since $r^{-1}(V)$ is affine and $r$ is proper on it, $r$ is finite on $r^{-1}(V)$. Every component of $\chi(M)$ has dimension at
least $1$: components containing an irreducible character by Thurston's dimension bound \cite[Proposition 3.2.1]{CS83}, and
the reducible characters are those of abelian representations, which form a family of dimension $b_1(M)\ge1$. The closure of the image
of each component has dimension at most $1$ \cite[\S2]{CCGLS94}. Hence $\dim V=1$, and every fiber of $r$ over $V$ is finite.

Let $V_1,\dots,V_t$ be the irreducible components of the closure of $r(\chi(M))$; they include $V$. For a slope $s=a/b$ let
$C_s=q(\{m^al^b=1\})$. Distinct slopes give curves $C_s$ with finite intersection, so each one-dimensional $V_i$ lies in at most one
$C_s$; let $E$ be the finite set of these exceptional slopes.

\emph{Isolation.} Let $s\notin E$, and $y\in V\cap C_s$ non-central and non-parabolic. Let $\rho\in r^{-1}(y)$. The semisimple
representative of $\rho$ restricts to a diagonalizable representation of $\pi_1T^2$ sending $a\mu+b\lambda$ to $I$, so $\rho$ is a
character of $M(s)$, and it is non-central since $y$ is. Near $\rho$, $\chi(M(s))$ lies in $r^{-1}(C_s)$. Each component $W$ of $\chi(M)$
through $\rho$ satisfies $\dim W\ge1$, and $r(W)$ is not the point $y$ (otherwise $W$ would lie in the finite fiber $r^{-1}(y)$), so the
closure of $r(W)$ is a one-dimensional $V_i$ through $y$, and $V_i\cap C_s$ is finite because $s\notin E$. Hence near $\rho$,
$\chi(M(s))$ lies in the union of the fibers of $r$ over finitely many points; shrinking the neighborhood, only the fiber over $y$
remains, which is finite. So $\rho$ is isolated in $\chi(M(s))$.

\emph{Density.} It remains to show that $V$ contains infinitely many points $y\in C_s$, $s\notin E$, which are non-central and
non-parabolic. Let $\tilde V\subset(\C^*)^2$ be an irreducible component of $q^{-1}(V)$, a curve, and $\bar V$ its smooth
projective model. Since $m$ and $l$ are not both constant, they have zeros or poles at some points $P_1,\dots,P_u$ of
$\bar V\setminus\tilde V$, with orders $v_j=(\operatorname{ord}_{P_j}m,\operatorname{ord}_{P_j}l)\in\Z^2$ not all zero. For a slope $(a,b)$ with
$(a,b)\cdot v_j\neq0$ for all non-zero $v_j$, the function $f_{a,b}=m^al^b$ has a zero or a pole at every point of $\bar V\setminus\tilde V$,
so all its finite non-zero values, in particular $1$, are attained on $\tilde V$; and its degree $\sum_j\max(0,(a,b)\cdot v_j)$ tends to
infinity with $(a,b)$. The differential of $\log f_{a,b}$ is $a\,dm/m+b\,dl/l$; at the finitely many points where $dm/m$ and $dl/l$ both
vanish, and for the finitely many slopes for which $a\,dm/m+b\,dl/l$ vanishes identically, the zeros of $f_{a,b}-1$ may be multiple;
for all other slopes they are simple except at finitely many fixed points. Hence the number of distinct points of $\tilde V$ with
$f_{a,b}=1$ tends to infinity, and their images give infinitely many points of $V\cap\bigcup_{s\notin E}C_s$. Removing the finitely many
central and parabolic points, the remaining set is infinite, hence Zariski dense in the irreducible curve $V$.
\end{proof}

\begin{proof}[Proof of Theorem~\ref{thm:AJ}]
Let $z'\in\widetilde{\mathcal I}_M$, with $z=(A+1)^kz'\in\mathcal I_M$. By Lemma~\ref{lem:dense} it suffices to show that
$\varepsilon(z')(y)=0$ for every point $y$ given by that lemma. Fix such a $y$, a slope $s$, and $\rho\in r^{-1}(y)$, an isolated
non-central point of $\chi(M(s))$. Since $V$ is defined over $\bar\Q$ and $y$ is an isolated point of the finite set $V\cap C_s$,
$y$ and $\rho$ are defined over a number field $K$. Apply Section~\ref{sec:loc} to $M(s)$ and the point $\rho$, and let $p\notin S$.

\emph{Step 1: the relation at roots of unity.} The inclusion $M\subset M(s)$ induces $\mathcal S(T^2)$-linear maps
$\mathcal S(M;R)\to\mathcal S(M(s);R)$. Specializing $z\cdot\varnothing=0$ at $A=\xi$ gives $(\xi+1)^kz'(\xi)\cdot\varnothing=0$ in
$\mathcal S_\xi(M(s);L)$, and $\xi+1\neq0$, so $z'(\xi)\cdot\varnothing=0$ in $\mathcal S_\xi(M(s);L)$.

\emph{Step 2: the relation in the integral localized module.} Let $w=e_\rho\cdot(z'(\xi)\cdot\varnothing)\in W_{\rho,\cO}$, where the
action of $\mathcal S(T^2;\cO)$ on $\mathcal S_\xi(M(s);\cO)$ commutes with that of $e_\rho$ by transparency of the threaded image. By Step 1,
$w$ maps to $0$ in $W_{\rho,\cO}\otimes L$. Since $\rho$ is isolated and non-central, $W_{\rho,\cO}$ is free (Theorem~\ref{thm:Kit} and
Proposition~\ref{prop:W}(c)), hence torsion free, so $w=0$.

\emph{Step 3: reduction modulo $\fp$.} At $A=-1$, the action of $\mathcal S_{-1}(T^2)$ on $\mathcal S_{-1}(M(s))\cong\C[\chi(M(s))]$ is
multiplication by $r^*$, compatibly with Theorem~\ref{thm:PS}. Hence, by Proposition~\ref{prop:W}(b), the image of $w$ in
$W_{\rho,\cO}\otimes\kk$, the local ring of $\bar\rho^{(1/p)}$, is the class of $r^*\varepsilon(z')$, where $\varepsilon(z')$ has
coefficients in $\Z$ and is reduced modulo $p$. Since $w=0$, this class is $0$, so in particular its value at $\bar\rho^{(1/p)}$
vanishes. As $\varepsilon(z')$ is defined over $\F_p$, this value is $\varphi^{-1}\bigl(\varepsilon(z')(\bar y)\bigr)$. Hence
$\varepsilon(z')(y)\in\fp$.

\emph{Step 4: conclusion.} Step 3 holds for every prime $\fp$ of $K$ above an odd prime $p\notin S$. An algebraic number lying in
infinitely many prime ideals is $0$, so $\varepsilon(z')(y)=0$.
\end{proof}

\begin{remark}
Properness is used only in Lemma~\ref{lem:dense}, to ensure that the characters of the fillings over points of $V$ are isolated. If
$r$ is not proper over $V$, some component of $\chi(M)$ collapses onto a point of $V$, the corresponding characters of the fillings are
not isolated, and Step 2 fails: the integral localized modules need not be torsion free. When $k=0$, Theorem~\ref{thm:AJ} is immediate
at $A=-1$ for all components of $r(\chi(M))$.
\end{remark}

\end{document}